\documentclass[preprint,12pt]{elsarticle}

\usepackage{amssymb}

\usepackage[utf8]{inputenc}
\usepackage{lmodern} 
\usepackage[T1]{fontenc}
\usepackage{microtype}

\usepackage{graphicx}
\usepackage{float}
\usepackage[hypcap]{caption}
\usepackage{subcaption}
\usepackage{algorithm2e}
\usepackage{array}
\usepackage{algorithmic}

\usepackage{url}

\usepackage{textcomp}
\usepackage{booktabs}
\usepackage{array}

\usepackage{amsfonts}

\usepackage{geometry}
\usepackage{tikz}
\usetikzlibrary{trees,positioning,shapes}

\usepackage{mathtools}
\usepackage{amssymb}
\usepackage{amsthm}
\usepackage{amsmath}
\usepackage{xcolor, colortbl}
\usepackage{appendix}

\usepackage{soul}
\usepackage{pgfplots,tikz}
\usepackage[eulergreek]{sansmath}
\usepackage{listings}

\usepackage[english]{babel}
\protect

\protect

\usepackage[colorlinks=true, linkcolor=blue, urlcolor=blue]{hyperref}

\journal{Computer and Mathematics with Applications}

\begin{document}

\begin{frontmatter}



\title{$h$-Adaptive Robust Variational Physics Informed Neural Networks}


\affiliation[inst1]{organization={AGH University of Krakow, Faculty of Computer Science},
            addressline={Al. Mickiewicza 30}, 
            city={Krak\'ow},
            postcode={30-059}, 
            country={Poland}}

\author[inst1]{Maciej Paszy\'nski}

\author[inst1]{Olha Titova}

\author[inst1]{Marcin \L{}o\'s}

\begin{abstract}
Bubnov-Galerkin formulations employ mesh-based discretizations of the trial and test spaces. The quality of the solution can be improved by using the adaptive algorithm that enhances both the trial and test spaces. The Petrov-Galerkin method, on the contrary, uses different trial and test spaces, and the quality of the solution for the fixed trial space can be improved by using an adaptive algorithm on the test space. The Variational Physics-Informed Neural Networks (VPINNs) replace the trial vector space with a neural network, a manifold that approximates the quality of the solution. The Robust VPINN (RVPINN) method relates the true error of the neural network solution to the test norm of the Riesz representative of the residual. In this paper, we show that by fixing the trial space (as in the Petrov-Galerkin method) and representing it as the neural network manifold (rather than the trial vector space), we can improve the quality of the solution by running the adaptive algorithm on the test space. We employ the $h$ adaptive finite element method to perform $h$ refinements on the computational mesh used to compute the Riesz representative of the residual (a computational problem that is always symmetric and positive-definite). We test our methodology on the L-shape domain model problem and on the non-linear Allen-Cahn problem.
\end{abstract}


\end{frontmatter}

\section{Introduction}

The Physics Informed Neural Network proposed in 2019 by Prof. George Karniadakis revolutionized the way in which neural networks find solutions to initial-value problems described using partial differential equations \cite{c1} This method treats the neural network as a function approximating the solution of the given partial differential equation $u (x) = PINN (x)$. After computing the necessary differential operators, the neural network and its appropriate differential operators are inserted into the partial differential equation. The residual of the partial differential equation and the boundary-initial conditions are used to construct the loss function. The learning process involves sampling the loss function at different points by calculating the PDE residual and the initial-boundary conditions. PINNs have been successfully applied to solve a wide range of problems, from fluid mechanics \cite{cc3,cc34}, in particular Navier-Stokes equations \cite{cc29,cc42,cc45}, wave propagation \cite{cc38,cc33,cc12}, phase-field modeling \cite{cc15}, biomechanics \cite{cc1,cc27}, quantum mechanics \cite{cc21}, electrical engineering \cite{cc36}, problems with point singularities \cite{cc19}, uncertainty qualification \cite{cc46}, dynamic systems \cite{cc44,cc24}, to inverse problems \cite{cc6,cc32}. 

A natural continuation of PINNs into the concept of weak residuals is the so-called Variational PINNs (VPINNs) \cite{vpinn1}. VPINN uses the idea of a variational formulation, in which we choose a trial space to approximate the solution and a test space to define the variation (for “averaging” the PDE over a given domain). VPINN simplifies the network learning process by reducing the derivative order in the variational formulation and applying “averaging” via integrals and test functions (a dot product in the $L^2$ space). VPINN employs a variational loss function to minimize during training. The VPINN method has also found several applications, from Poisson and advection-diffusion equations \cite{vpinn2}, non-equilibrium evolution equations \cite{vpinn3}, solid mechanics \cite{vpinn4}, fluid flow \cite{vpinn5}, and inverse problems \cite{vpinn6}, among others.

Similarly to PINN, the VPINN loss function is not robust. It can be arbitrarily far from the true error; that is, the difference between the exact solution and its neural network approximation in a suitable Sobolev norm. A robust version of the VPINN, the Robust Variational Physics Informed Neural Networks (RVPINNs), has been introduced in \cite{rvpinn}, and its collocation-based extension~\cite{crvpinn} has also been proposed. In the Robust VPINN, we modify the loss function so that it is robust; that is, it bounds the true error from above and below.

Consider a variational problem of the following form: find~$u \in U$ such that
\begin{equation}
    b(u, v) = l(v) \quad \forall v \in V
\end{equation}
where~$U$ and~$V$ are appropriate Sobolev spaces defined on a domain~$\Omega \subset \mathbb{R}^n$. In the RVPINN method, we seek~$u$ by approximating it with a neural network, i.e., $u \approx u_\theta$, which is trained by minimizing the dual norm of the residual~$r_\theta(v) = b(u_\theta, v) - l(v)$, given by
\begin{equation}
    \|r_\theta\|_{V^*} = \sup_{0 \neq v \in V} \frac{r_\theta(v)}{\|v\|_V}
\end{equation}
Assuming $b$ is continuous and inf-sup stable; that is, there exist constants~$C,\ \gamma > 0$ such that
\begin{equation}
    |b(u, v)| \leq C\|u\|_U \|v\|_V \quad \forall u \in U, v \in V
\end{equation}
and
\begin{equation}
    \sup_{0 \neq v \in V} \frac{b(u, v)}{\|v\|_V \|u\|_U} \geq \gamma
    \quad \forall u \in U,
\end{equation}
the error $\|u - u_\theta\|_U$ can be bounded above and below by a multiple of~$\|r_\theta\|_{V^*}$, so that the loss used during the training of the neural network is a robust indicator of the true error \cite{rvpinn}. Since $V$ is typically infinite dimensional, this norm is impossible to compute exactly, and we replace it with an approximation using a finite dimensional subspace~$V_h \subset V$ defined on a discrete computational mesh, in the spirit of the Finite Element Method. The residual norm is then computed as
\begin{equation}
    \|r_\theta\|^2_{V_h^*} =
    \mathbf{r}_\theta^T G^{-1} \mathbf{r}_\theta
\end{equation}
where $\mathbf{r}_\theta=(r_\theta(v_i))_{i = 1}^N$, $v_i$ are the basis functions of the discrete test space~$V_h$, and~$G_{ij}=(v_i, v_j)_{V_h}$ is the Gram matrix of~$V_h$.

The quality of the loss function, and therefore the solution obtained by using it for training, depends on the choice of the discrete test space~$V_h$. Given any fixed test space, the $V_h^*$ norm of the residual is a robust approximation of the error~$\|u - u_\theta\|_U$ up to an oscillation term originating from the discrepancy between~$V_h$ and~$V$ \cite{rvpinn}, which means that from some point during the NN training, a further decrease in loss does not imply an improvement in the solution. The idea of $h$-RVPINN is to counteract this by refining the discrete test space during the learning process using the ideas of \emph{h-adaptive} FEM. This can be done by using existing $h$-adaptive FEM codes to compute the residual representative~$\phi_\theta \in V$, which amounts to solving the problem
\begin{equation}
    (\phi_\theta, v)_V = b(u_\theta, v) - l(v) \quad \forall v \in V
\end{equation}
using \emph{h-adaptive} FEM. Since by definition~$\|r_\theta\|_{V^*}=\|\phi_\theta\|_V$, the mesh and test space refinements produced by \emph{h-adaptive} FEM to obtain an accurate representation of~$\phi_\theta$ also improve the accuracy of the loss function approximation. Once the FEM code has produced the matrices necessary to compute $\|r_\theta\|^2_{V_h^*}$, the neural network training can use them until the oscillation error of the new test space starts to dominate again (this can be detected using suitable \emph{a posteriori} \emph{h-adaptive} FEM error estimates), at which point another test space adaptation step is performed. For the numerical experiments presented in the paper we employ FeniCS software.

The structure of the paper is as follows. In Section 2, we formally introduce the $h$-adaptive finite element method that we employ to adapt the test space of RVPINN. The following Section 3 introduces the meshless version of the RVPINN that works with collocation points. In Section 4, we introduce the $h$-adaptive robust VPINN method. In the next Section 5, we present numerical experiments, and we conclude the paper in Section 6.

\section{$h$-adaptive finite element method}
\label{sec:h_adaptive_fem}

In this section, we describe an $h$-adaptive finite element method based on triangular finite elements. The polynomial degree $p$ is fixed throughout the computation. Adaptivity is achieved exclusively by local subdivision of the elements. In particular, a marked triangle is subdivided into smaller triangles by connecting the midpoints of its edges. The polynomial degree is not increased during the refinement process.

\subsection*{Definition 1. 2D reference triangular finite element} The reference two-dimensional triangular finite element is defined on
\begin{equation}
    \hat{K}=\left\{(\xi_1,\xi_2)\in\mathbb{R}^2:\xi_1\geq0,\;\xi_2\geq0,\;\xi_1+\xi_2\leq1\right\}
    \label{eq:reference_triangle}
\end{equation}

The three vertices of the reference triangle are $\hat{a}_1=(0,0),$ $\hat{a}_2=(1,0),$ $\hat{a}_3=(0,1).$
Let $p$ be a fixed polynomial degree. The approximation space is the total-degree polynomial space
\begin{equation}
    X(\hat{K})=P^p(\hat{K})= \operatorname{span}\left\{\xi_1^i\xi_2^j:i,j\geq0,\; i+j\leq p\right\}.
    \label{eq:triangle_polynomial_space}
\end{equation}

The dimension of this space is
$\dim P^p(\hat{K})=\frac{(p+1)(p+2)}{2}.$ It is convenient to introduce the barycentric coordinates
$\lambda_1=1-\xi_1-\xi_2,$ $\lambda_2=\xi_1,$ $\lambda_3=\xi_2.$
They satisfy \mbox{$\lambda_1+\lambda_2+\lambda_3=1.$} A convenient basis of $P^p(\hat K)$ is given by the Bernstein polynomial
basis
$\displaystyle\hat{\phi}_{ijk}(\xi_1,\xi_2)=\frac{p!}{i!j!k!}
\lambda_1^i \lambda_2^j \lambda_3^k,$ $i+j+k=p,$ where $i,j,k\geq0.$
There are exactly $\frac{(p+1)(p+2)}{2}$ such basis functions. For example, the three vertex basis functions are
$\hat{\phi}_1=\lambda_1^p,$ $\hat{\phi}_2=\lambda_2^p,
$ $\hat{\phi}_3=\lambda_3^p.$
For the lowest-order case $p=1$, these reduce to the standard linear
hat functions
$\hat{\phi}_1=1-\xi_1-\xi_2,$ $\hat{\phi}_2=\xi_1,$ $\hat{\phi}_3=\xi_2.$ For the quadratic case $p=2$, there are six basis functions $\hat{\phi}_{200}=\lambda_1^2=(1-\xi_1-\xi_2)^2$,
$\hat{\phi}_{020}=\lambda_2^2=\xi_1^2$,
$\hat{\phi}_{002}=\lambda_3^2=\xi_2^2$,
$\hat{\phi}_{110}=2\lambda_1\lambda_2=2(1-\xi_1-\xi_2)\xi_1$,
$\hat{\phi}_{011}=2\lambda_2\lambda_3=2\xi_1\xi_2$,
$\hat{\phi}_{101}=2\lambda_1\lambda_3=2(1-\xi_1-\xi_2)\xi_2$.

\subsection*{Definition 2. Physical triangular finite element}
A physical triangular finite element is defined as $\left(K,\,X(K)\right),$ where $K\subset\mathbb{R}^2$ is a triangle obtained from the reference triangle by an affine mapping\  \mbox{$\mathbf{x}=x_K(\boldsymbol{\xi})=\mathbf{x}_1+J_K\boldsymbol{\xi},$} with $\boldsymbol{\xi}=\begin{bmatrix}
\xi_1\\
\xi_2
\end{bmatrix},\ 
\mathbf{x}=
\begin{bmatrix}
x_1\\
x_2
\end{bmatrix}.$
For a physical triangle with vertices
$\mathbf{x}_1,\ \mathbf{x}_2,\ \mathbf{x}_3,$ the mapping can be written as
$\mathbf{x}=\lambda_1\mathbf{x}_1+\lambda_2\mathbf{x}_2+\lambda_3\mathbf{x}_3.$
The physical approximation space is
$X(K)=\left\{\chi=\hat{\chi}\circ x_K^{-1}:\hat{\chi}\in P^p(\hat K)
\right\}.$ The polynomial degree $p$ is fixed on every triangle in the mesh.

\subsection*{Definition 3. Strong formulation of the 2D elliptic
boundary-value problem}
Let $\Omega\subset\mathbb{R}^2$ be a bounded domain. We consider the problem of finding $u:\Omega\rightarrow\mathbb{R}$ such that
\begin{equation}
    -\sum_{i=1}^{2}\frac{\partial}{\partial x_i}\left(\sum_{j=1}^{2} a_{ij}(\mathbf{x})\frac{\partial u}{\partial x_j}\right)+\sum_{j=1}^{2} b_j(\mathbf{x})\frac{\partial u}{\partial x_j}+c(\mathbf{x})u=f(\mathbf{x}) \qquad\text{in }\Omega,
    \label{eq:strong_form_triangle}
\end{equation}
subject to $u=u_D$ on $\Gamma_D,\ $ 
$\displaystyle\sum_{i=1}^{2}\sum_{j=1}^{2}a_{ij}(\mathbf{x})\frac{\partial u}{\partial x_j}n_i=g$ on $\Gamma_N$. The boundary is decomposed as $\partial\Omega=\Gamma_D\cup\Gamma_N.$

\subsection*{Definition 4. Variational formulation}
Define the space
\begin{equation}
    V=\left\{v\in H^1(\Omega): v=0 \text{ on }\Gamma_D\right\}. \label{eq:test_space_triangle}
\end{equation}
Let $\tilde u_D$ be a lifting of the Dirichlet boundary condition that satisfies $\operatorname{tr}(\tilde u_D)=u_D$ on $\Gamma_D.$ The variational problem is to find $u\in\tilde u_D+V$ such that $b(u,v)=l(v),$ $\forall v\in V.$ The bilinear form is
\begin{equation}
    b(u,v)=\int\limits_\Omega \left(\sum_{i=1}^{2}\sum_{j=1}^{2} a_{ij}\frac{\partial u}{\partial x_j}\frac{\partial v}{\partial x_i}+\sum_{j=1}^{2} b_j \frac{\partial u}{\partial x_j}v+ cuv\right)\,d\mathbf{x}, \label{eq:bilinear_triangle}
\end{equation}

\begin{equation}
    l(v)=\int\limits_\Omega fv\,d\mathbf{x} +\int\limits_{\Gamma_N} gv\,ds.
    \label{eq:linear_triangle}
\end{equation}

\subsection*{Definition 5. Initial and refined triangular meshes}
Let $T_h=\{K\}$ be a triangular partition of $\Omega$ satisfying $\displaystyle\bigcup_{K\in T_h}K=\Omega,$ with non-overlapping element interiors. The parameter $h$ denotes the characteristic diameter of the triangles in the mesh. Since the polynomial degree $p$ is fixed, adaptive refinement is performed exclusively by decreasing the local element size. For a marked triangle $K=\operatorname{conv}\left\{\mathbf{x}_1,\mathbf{x}_2,\mathbf{x}_3 \right\}$, let the edge opposite to $\mathbf{x}_1$ (between $\mathbf{x}_2$ and $\mathbf{x}_3$) be the longest edge, and define its midpoint $\displaystyle\mathbf{m}_{23}=\frac{\mathbf{x}_2+\mathbf{x}_3}{2}$. The triangle is then subdivided by longest-edge bisection into two child triangles: $K=K_1\cup K_2$, where $K_1=\operatorname{conv} \left\{\mathbf{x}_1,\mathbf{x}_{2}, \mathbf{m}_{23}\right\}$ and $K_2=\operatorname{conv} \left\{\mathbf{x}_{1}, \mathbf{m}_{23},\mathbf{x}_{3}\right\}$ To preserve mesh conformity and eliminate hanging nodes, a mesh closure step is subsequently applied, recursively bisecting adjacent triangles that share a refined edge until no hanging nodes remain. Each resulting child triangle uses the same polynomial degree: $X(K_i)=P^p(K_i), i=1,\ldots,2.$


\subsection*{Definition 6. Finite element approximation space}
Let $T_h$ denote the current triangular mesh. The corresponding finite element space is
\begin{equation}
    V_h=\operatorname{span} \left\{e_h^i: e_h^i|_K\in P^p(K), K\in T_h\right\}. \label{eq:triangular_fe_space}
\end{equation}

The global basis functions $e_h^i$ are obtained by assembling the local polynomial basis functions while enforcing the required continuity across element boundaries. Let $T_{h'}$ denote a locally refined triangular mesh. Its approximation space is
\begin{equation}
    V_{h'}=\operatorname{span}\left\{e_{h'}^i: e_{h'}^i|_K\in P^p(K), K\in T_{h'}\right\}.
    \label{eq:refined_triangular_space}
\end{equation}

For a conforming refinement, $V_h\subset V_{h'}\subset V.$

\subsection*{Definition 7. Coarse mesh problem}
Let $N_h=\dim(V_h).$ The finite element approximation on the current mesh is \mbox{$\displaystyle u_h=\sum_{i=1}^{N_h} u_h^i e_h^i\in V_h.$} The coefficients are determined from \mbox{$b(u_h,e_h^n)=l(e_h^n), n=1,\ldots,N_h.$} Equivalently, $B_h\mathbf{u}_h=\mathbf{L}_h,$ where $(B_h)_{nm}=b(e_h^m,e_h^n),$ and
$(L_h)_n=l(e_h^n).$

\subsection*{Definition 8. Refined mesh problem}
Let $T_{h'}$ be a refined triangular mesh obtained by subdividing selected elements of $T_h$. The refined solution is $\displaystyle u_{h'}=\sum_{i=1}^{N_{h'}} u_{h'}^i e_{h'}^i \in V_{h'}.$ It satisfies \mbox{$b(u_{h'},e_{h'}^n)=l(e_{h'}^n), n=1,\ldots,N_{h'}.$} Equivalently, $B_{h'}\mathbf{u}_{h'}=\mathbf{L}_{h'}.$

\subsection*{Definition 9. Local error indicator}
For every triangle $K\in T_h$, define the local error indicator by $\eta_K=\left| u_{h'}-u_h \right|_{H^1(K)}.$ Equivalently, $\displaystyle\eta_K^2=\int\limits_K \left|\nabla u_{h'}-\nabla u_h \right|^2\,d\mathbf{x}.$ Triangles with large values of $\eta_K$ are considered insufficiently resolved and are candidates for refinement.

\subsection*{Definition 10. $h$-adaptive algorithm}
The $h$-adaptive triangular finite element algorithm consists of the following steps:

\begin{enumerate}
    \item Generate an initial triangular mesh $T_h$.
    \item Construct the finite element space $V_h$ using a fixed polynomial degree $p=2$.
    \item Solve the finite element problem on the current mesh to get $u_h$.
    \item Generate a fine mesh $T_{h'}$ by breaking elements of the current mesh.
    \item Construct the finite element space $V_{h'}$.
    \item Solve the finite element problem on the fine mesh to get $u_{h'}$.
    \item Compute a local error indicator $\eta_K$ for every triangle $K\in T_h$.
    \item Mark elements to refine where $\eta_K>0.33\cdot \eta_{max}$.
    \item Refine the coarse mesh and drop the fine mesh.
    \item Remove hanging nodes to obtain a conforming refined mesh.
    \item If $\eta_{max}>tolerance$, go to step 2.
\end{enumerate}

The resulting sequence of meshes is $T_{h_0}\longrightarrow T_{h_1} \longrightarrow T_{h_2}\longrightarrow \cdots,$ where the local element size decreases on the refined elements: $h_{k+1}(K)<h_k(K).$ The polynomial degree remains fixed for all refinement levels.

\subsection*{Definition 11. Assembly of the finite element system}
For every triangle $K\in T_h$, let $\{\phi_i\}_{i=1}^{n_K}$ denote the local polynomial basis. The local stiffness matrix is $B^K_{ij}=b_K(\phi_j,\phi_i),$ and the local load vector is $L^K_i=l_K(\phi_i).$ Let $(k,K)\longrightarrow I(k,K)$ denote the local-to-global mapping. The global matrix is assembled as $B_{I(k_1,K),I(k_2,K)}\mathrel{+}=B^K_{k_1k_2},$, and the global load vector is assembled according to $L_{I(k_1,K)}\mathrel{+}=L^K_{k_1}.$ The resulting global linear system is $B\mathbf{u}=\mathbf{L}.$

\subsection*{Definition 12. Element integrals and reference mapping}
For every triangle $K$, the local integrals are evaluated using the affine mapping from the reference triangle. The Jacobian matrix is
$\displaystyle J_K=\frac{\partial\mathbf{x}}{\partial\boldsymbol{\xi}}=\begin{bmatrix}\displaystyle
\frac{\partial x_1}{\partial \xi_1}
&
\displaystyle
\frac{\partial x_1}{\partial \xi_2}
\\[8pt]
\displaystyle
\frac{\partial x_2}{\partial \xi_1}
&
\displaystyle
\frac{\partial x_2}{\partial \xi_2}
\end{bmatrix}.$
For an affine triangular mapping, $J_K$ is constant within the element. The local bilinear form is
\begin{equation}
    b_K(\phi_i,\phi_j)= \int\limits_K\left(\sum_{r=1}^{2}\sum_{s=1}^{2}a_{rs}(\mathbf{x})\frac{\partial\phi_i}{\partial x_s}\frac{\partial\phi_j}{\partial x_r}+ \sum_{s=1}^{2}b_s(\mathbf{x})\frac{\partial\phi_i}{\partial x_s}\phi_j+c(\mathbf{x})\phi_i\phi_j\right)\,d\mathbf{x}. \label{eq:triangle_element_bilinear}
\end{equation}
Using $\mathbf{x}= x_K(\boldsymbol{\xi}),$ the volume integral can be transformed to the reference triangle:
\begin{equation}
    \begin{aligned}
    b_K(\phi_i,\phi_j)={}&\int\limits_{\hat K}\left(\sum_{r=1}^{2}\sum_{s=1}^{2}a_{rs}(x_K(\boldsymbol{\xi}))\frac{\partial\phi_i}{\partial x_s}\frac{\partial\phi_j}{\partial x_r}+\right.\\&\left.+\sum_{s=1}^{2}b_s(x_K(\boldsymbol{\xi}))\frac{\partial\phi_i}{\partial x_s}\phi_j+c(x_K(\boldsymbol{\xi}))\phi_i\phi_j\right)\left|\det J_K\right|\,d\boldsymbol{\xi}.
    \end{aligned}
\label{eq:triangle_reference_bilinear}
\end{equation}
The derivatives with respect to physical coordinates are obtained from \mbox{$\nabla_{\mathbf{x}}\phi=J_K^{-T}\nabla_{\boldsymbol{\xi}}\hat{\phi}.$} The local load vector is $\displaystyle L_i^K= \int\limits_K f(\mathbf{x})\phi_i(\mathbf{x})\,d\mathbf{x}+\int\limits_{\Gamma_N\cap K} g(\mathbf{x})\phi_i(\mathbf{x})\,ds.$ After transformation to the reference triangle,
\begin{equation}
    L_i^K=\int\limits_{\hat K} f(x_K(\boldsymbol{\xi})) \phi_i(x_K(\boldsymbol{\xi})) \left| \det J_K \right| \,d\boldsymbol{\xi}+\int\limits_{\Gamma_N\cap\partial\hat K} g(x_K(\boldsymbol{\xi})) \phi_i(x_K(\boldsymbol{\xi}))\,ds. \label{eq:triangle_reference_load}
\end{equation}

\subsection*{Definition 13. Local adaptive mesh refinement}
Let $\mathcal{R}_h\subset T_h$ denote the set of triangles selected for refinement, including adjacent triangles refined for conformity. The refined mesh is $\displaystyle T_{h'}=\left(T_h\setminus\mathcal{R}_h\right)\cup\bigcup_{K\in\mathcal{R}_h}\operatorname{children}(K).$ For every triangle $K\in \mathcal{R}_h$, $\operatorname{children}(K)=\{K_1,K_2\}.$ To maintain mesh conformity, neighboring triangles are bisected when necessary according to the mesh closure strategy. The polynomial degree remains unchanged.

\begin{figure}
    \centering
     \includegraphics[width=0.33\linewidth]{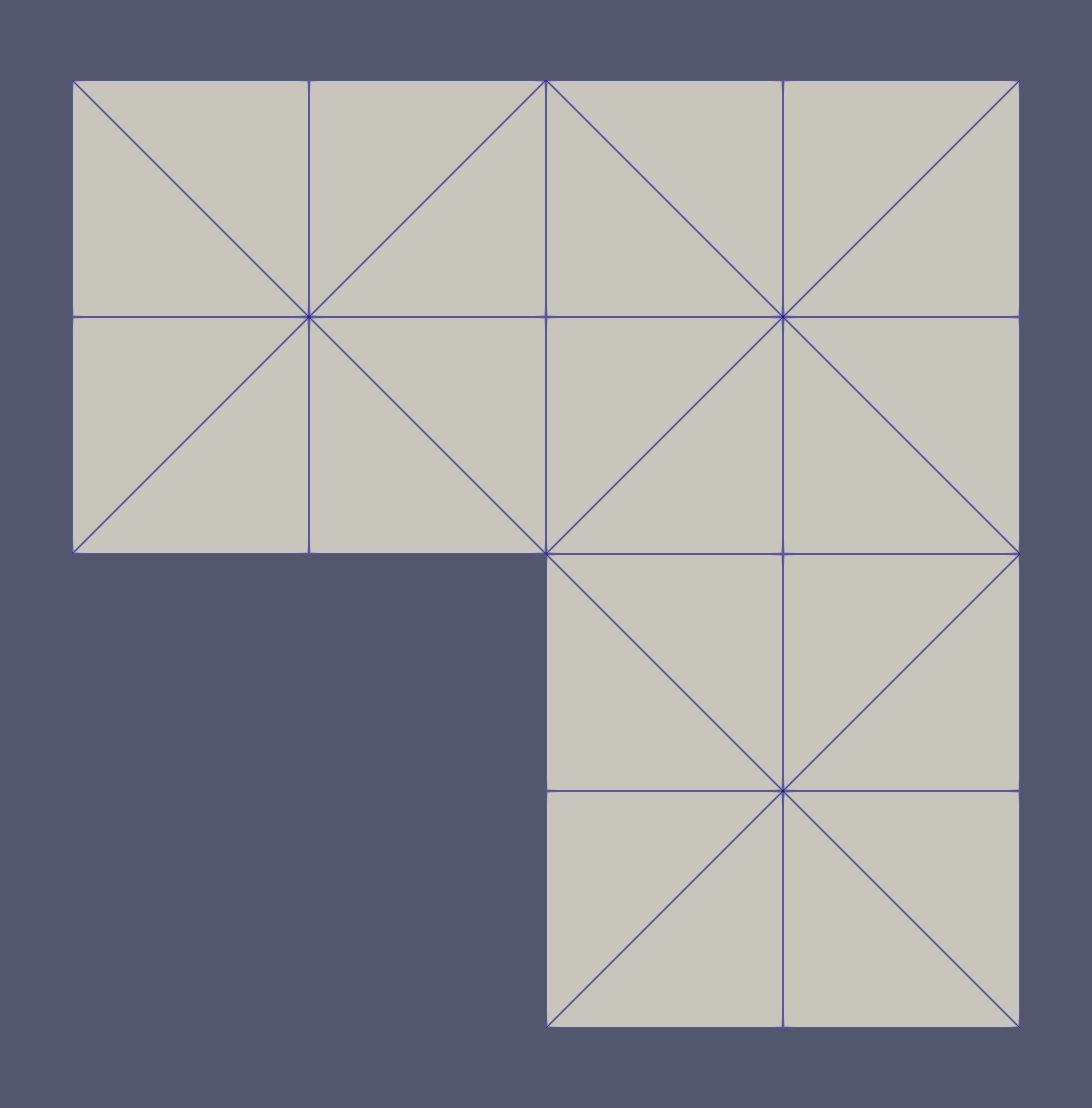}    \includegraphics[width=0.33\linewidth]{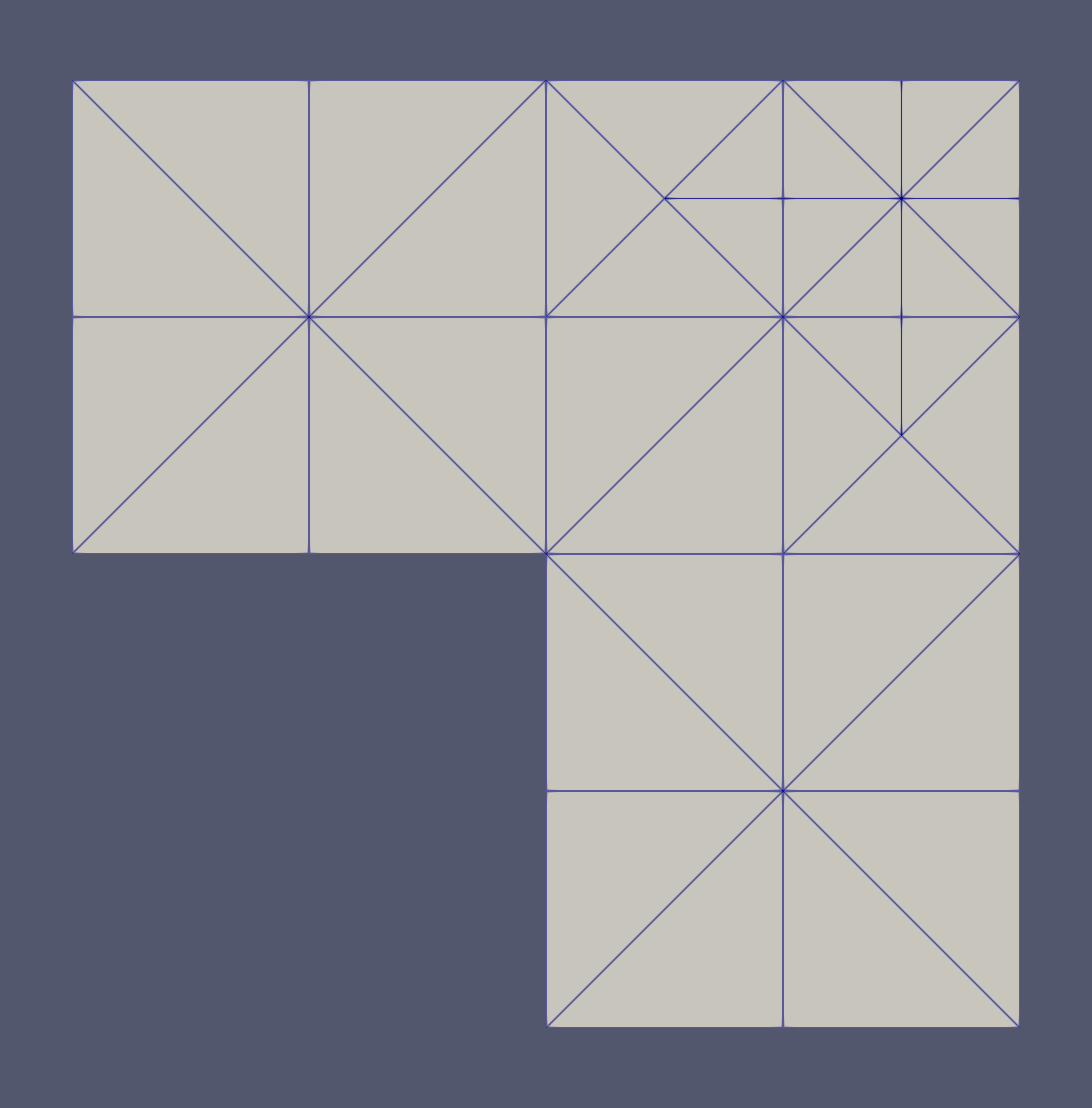} \\
    \includegraphics[width=0.33\linewidth]{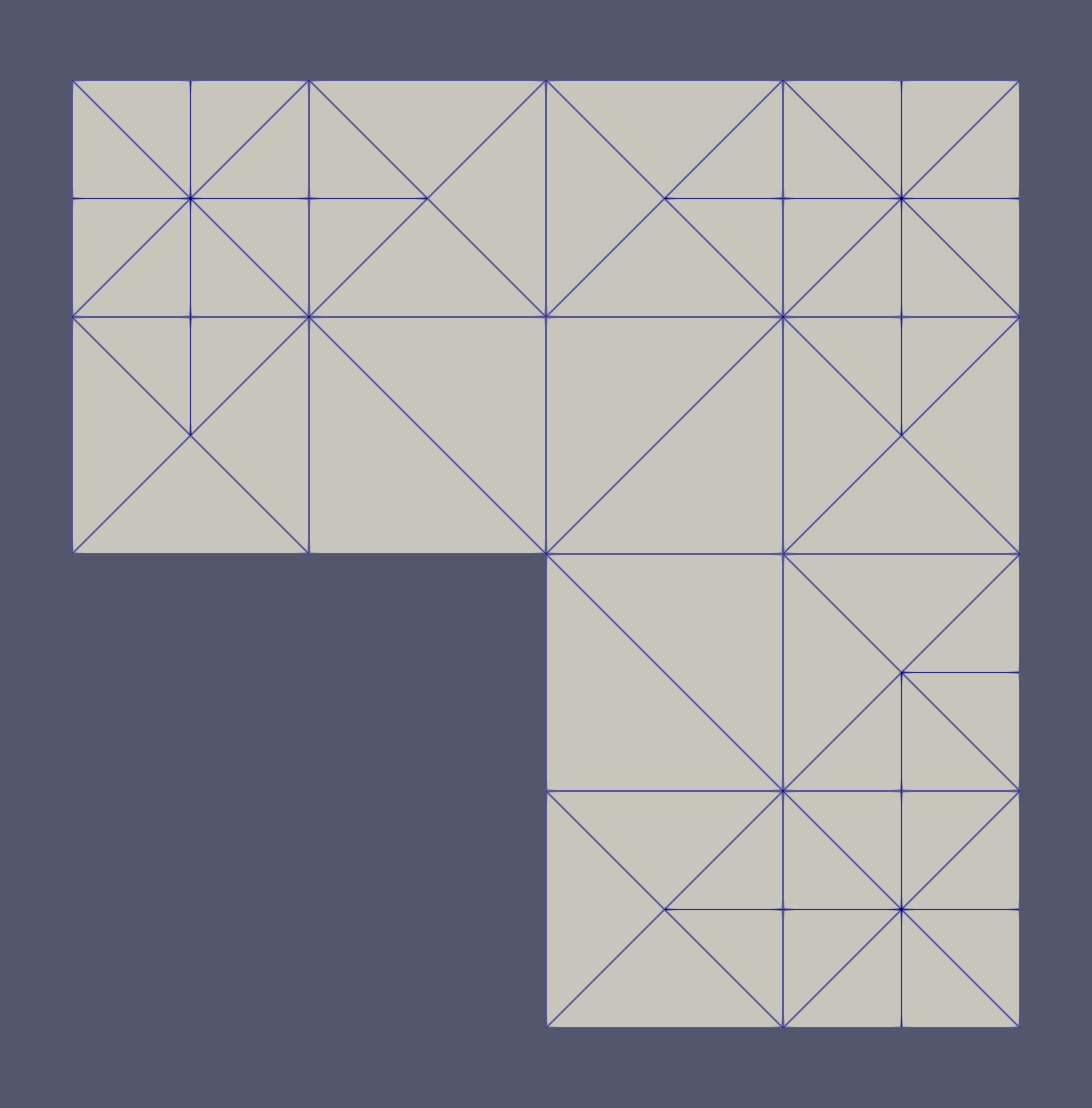}    \includegraphics[width=0.33\linewidth]{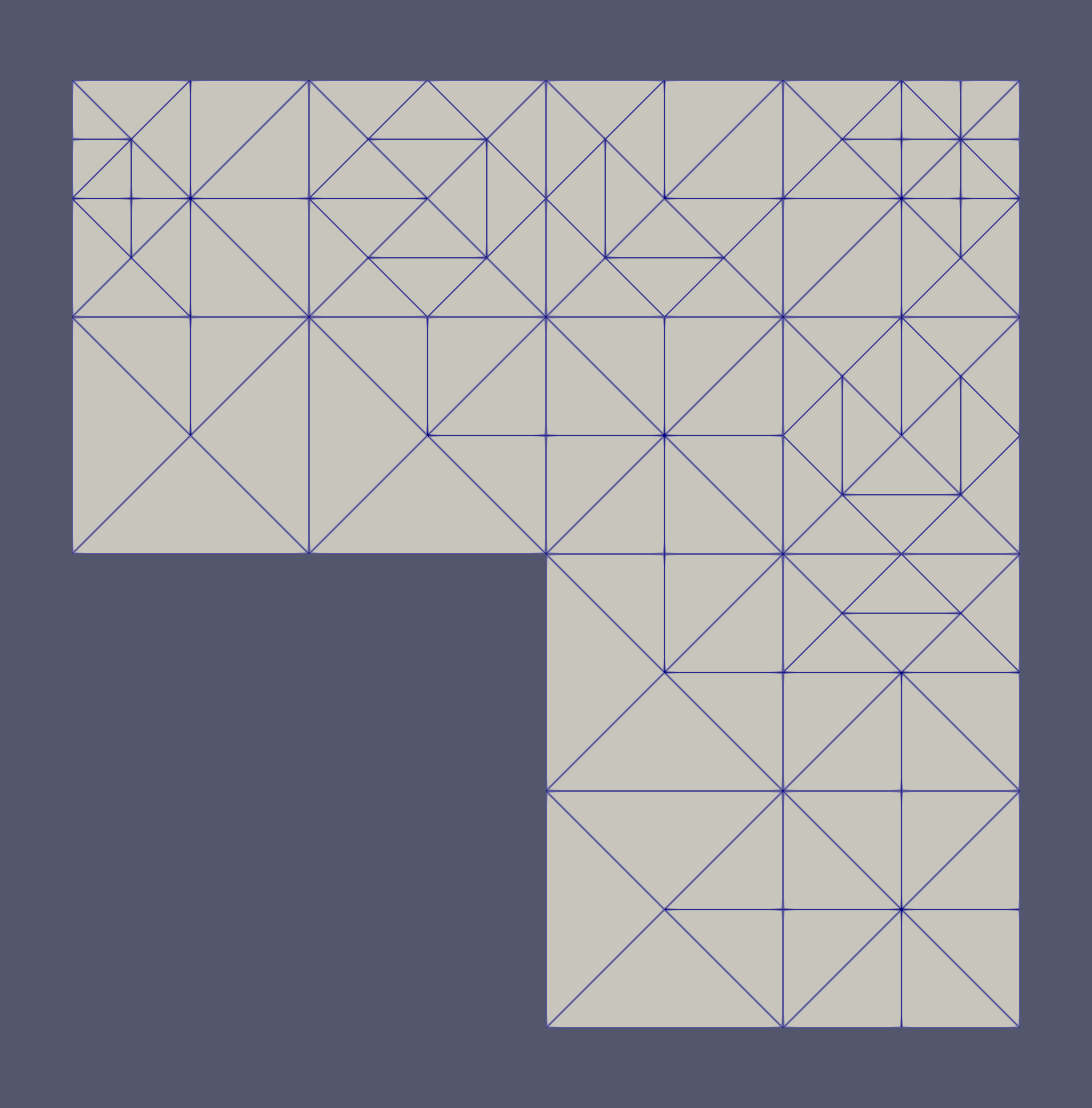}   
    \includegraphics[width=0.33\linewidth]{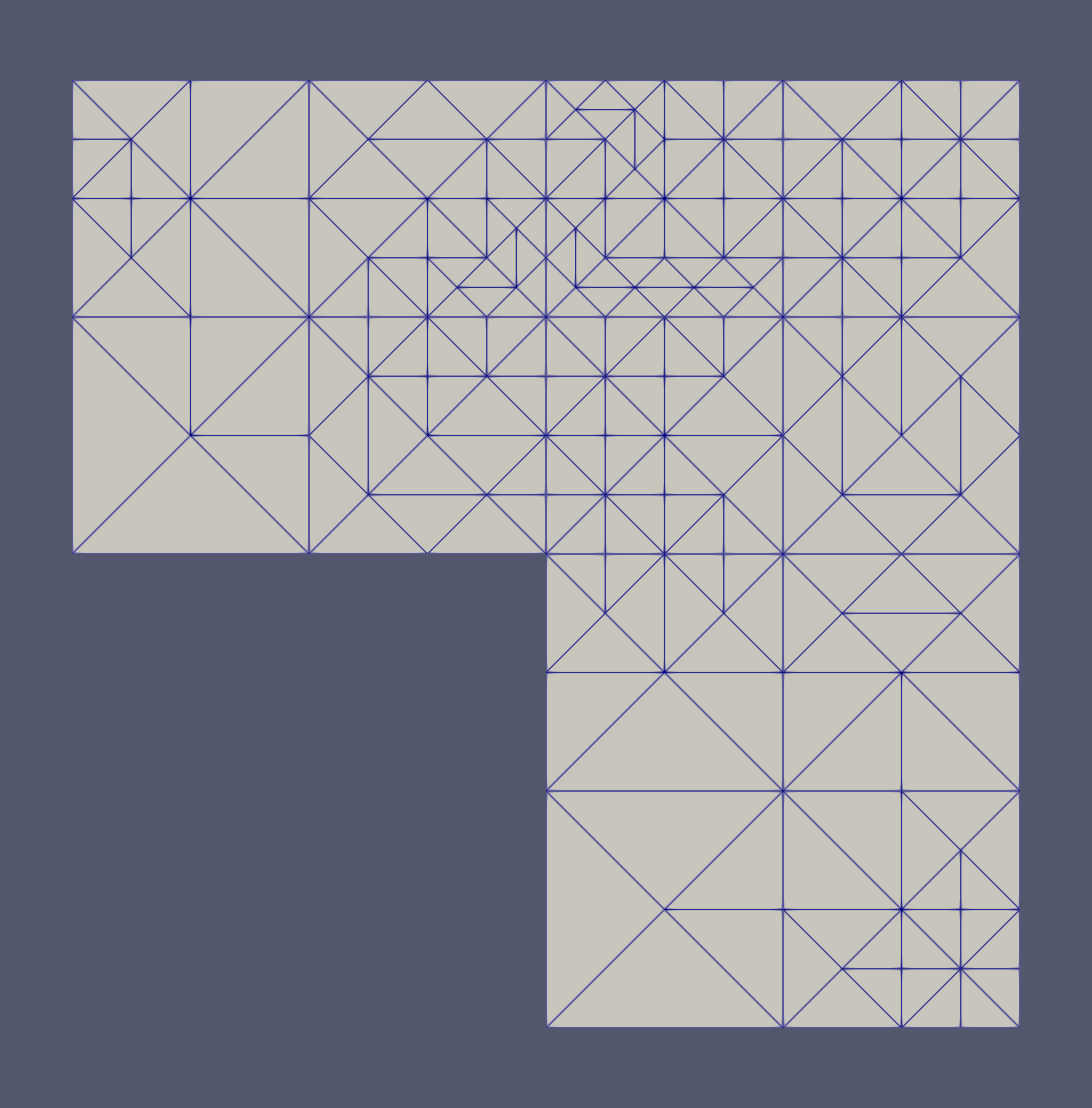}    \includegraphics[width=0.33\linewidth]{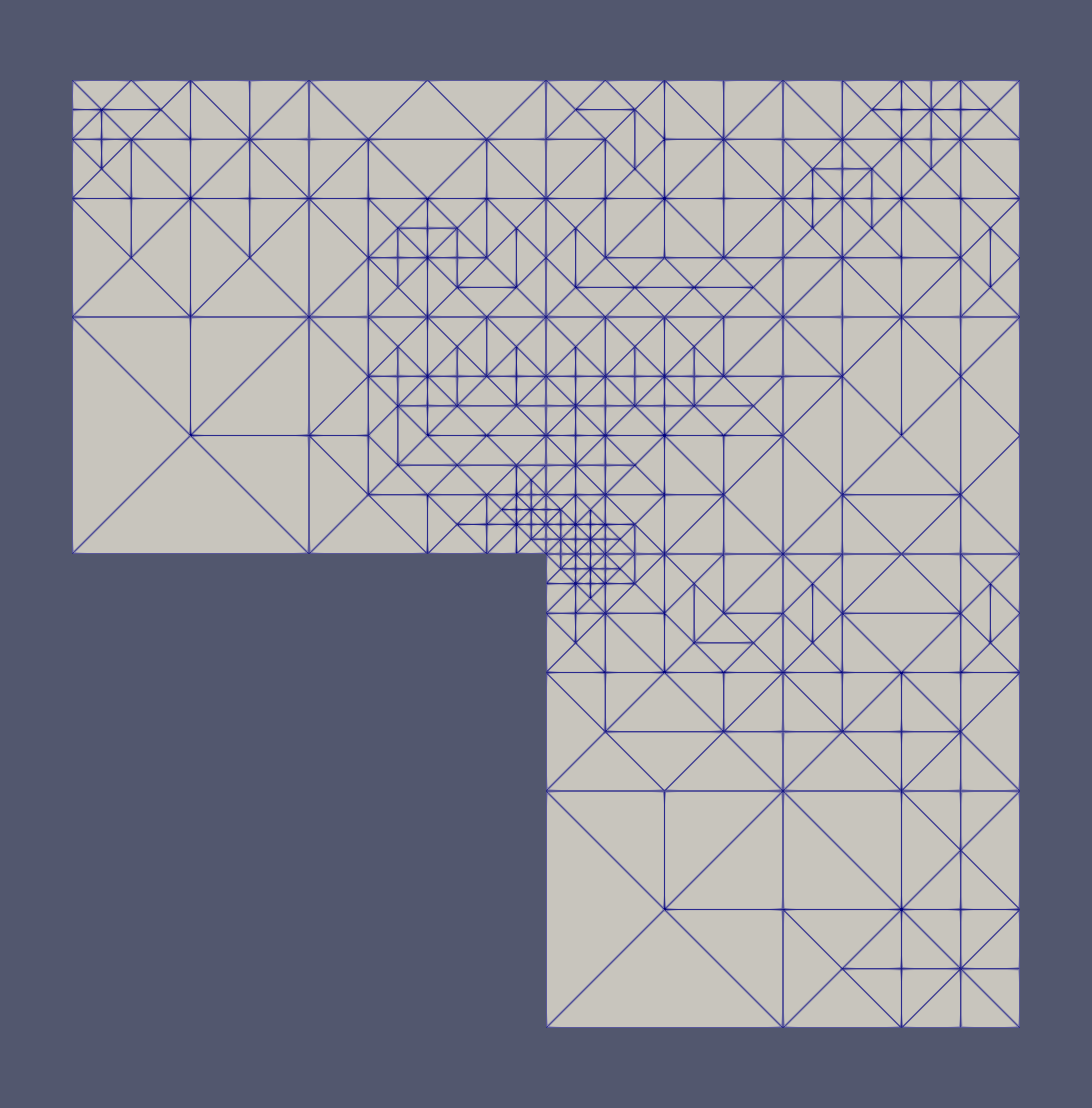}   
    \includegraphics[width=0.33\linewidth]{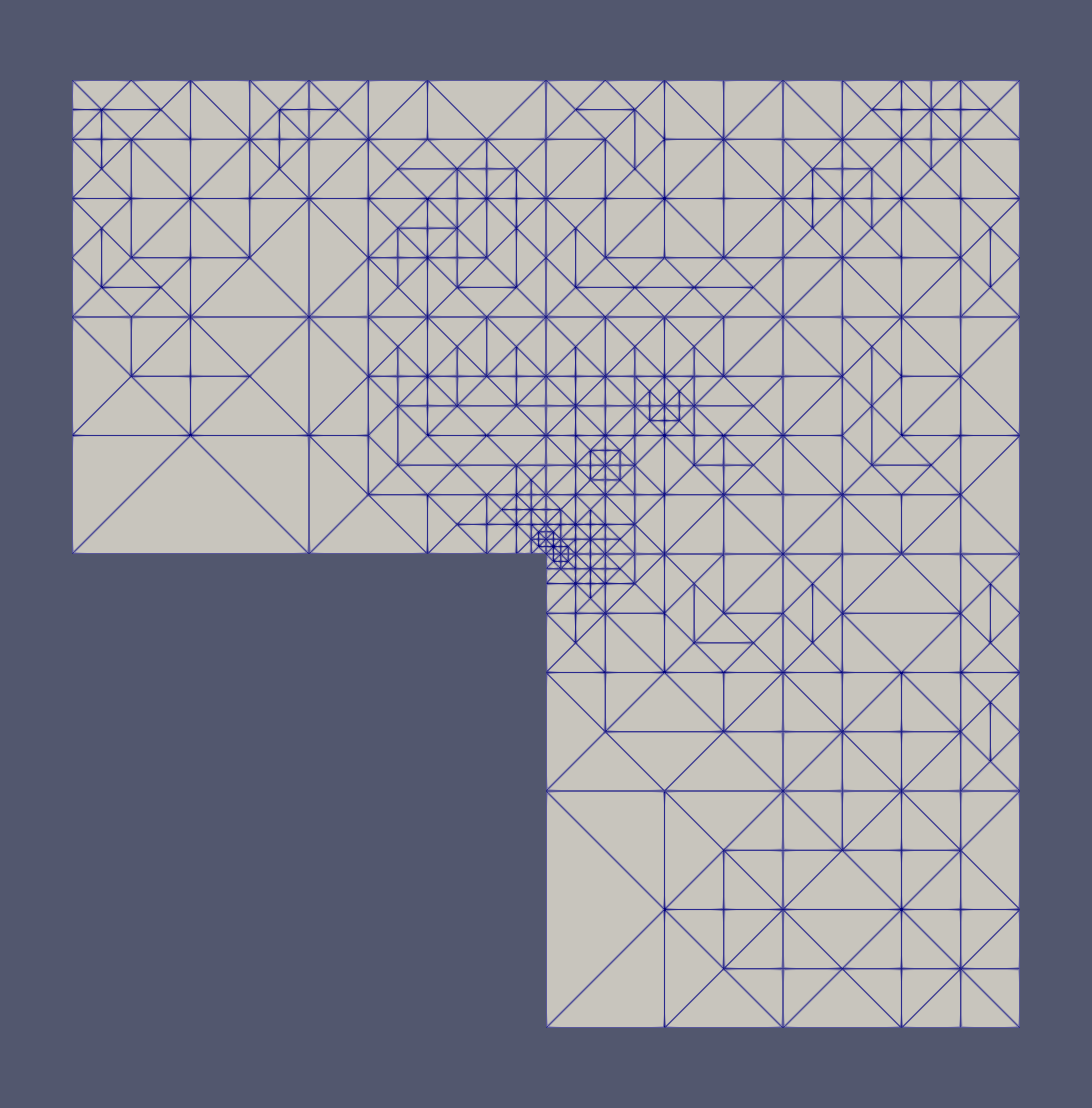}    \includegraphics[width=0.33\linewidth]{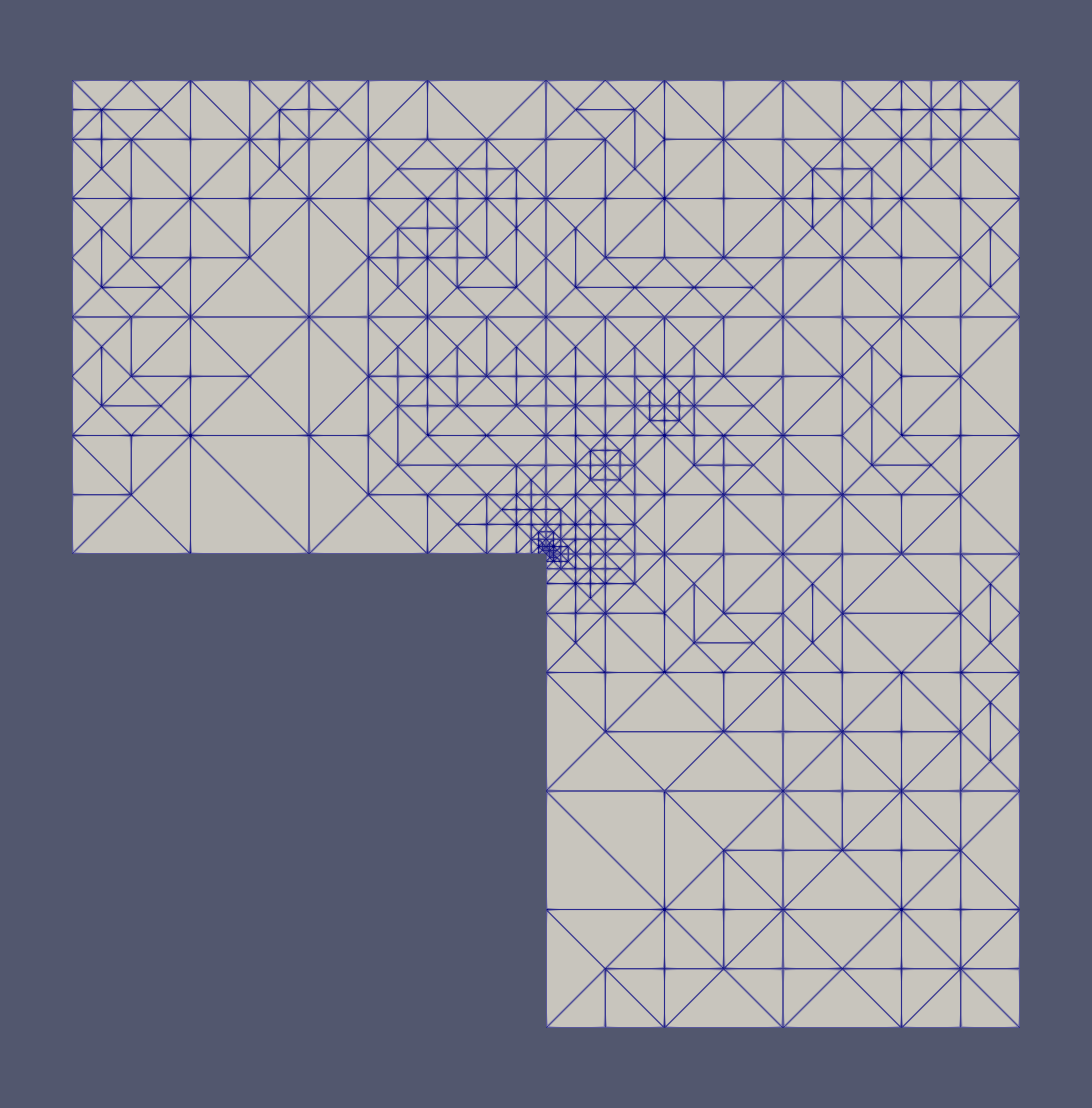}   
    \caption{A sequence of $h$-refined meshes.}
    \label{fig:3}
\end{figure}

\section{Meshless robust variational physics informed neural networks}

\begin{figure}
    \centering
    \includegraphics[width=0.5\linewidth]{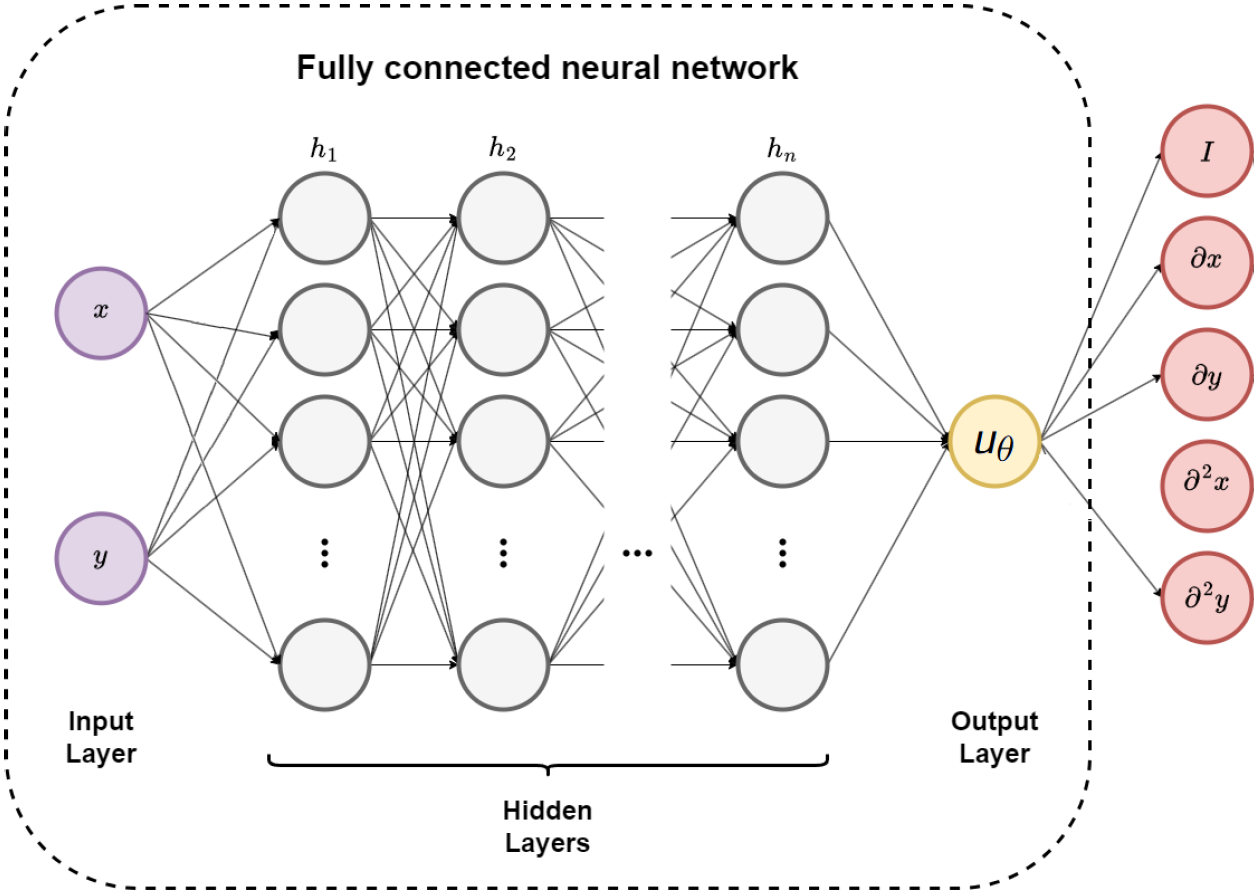}
    \caption{Neural network approximating the solution. The input to the neural network are the coordinates of the point $(x,y)$. The output from the neural network is the solution value at the point $(u(x,y)$. The automatic differentiation algorithms compute the first or second derivatives of the neural network solution with respect to spatial variables.}
    \label{fig:10}
\end{figure}

\begin{figure}
    \centering
    \includegraphics[width=0.7\linewidth]{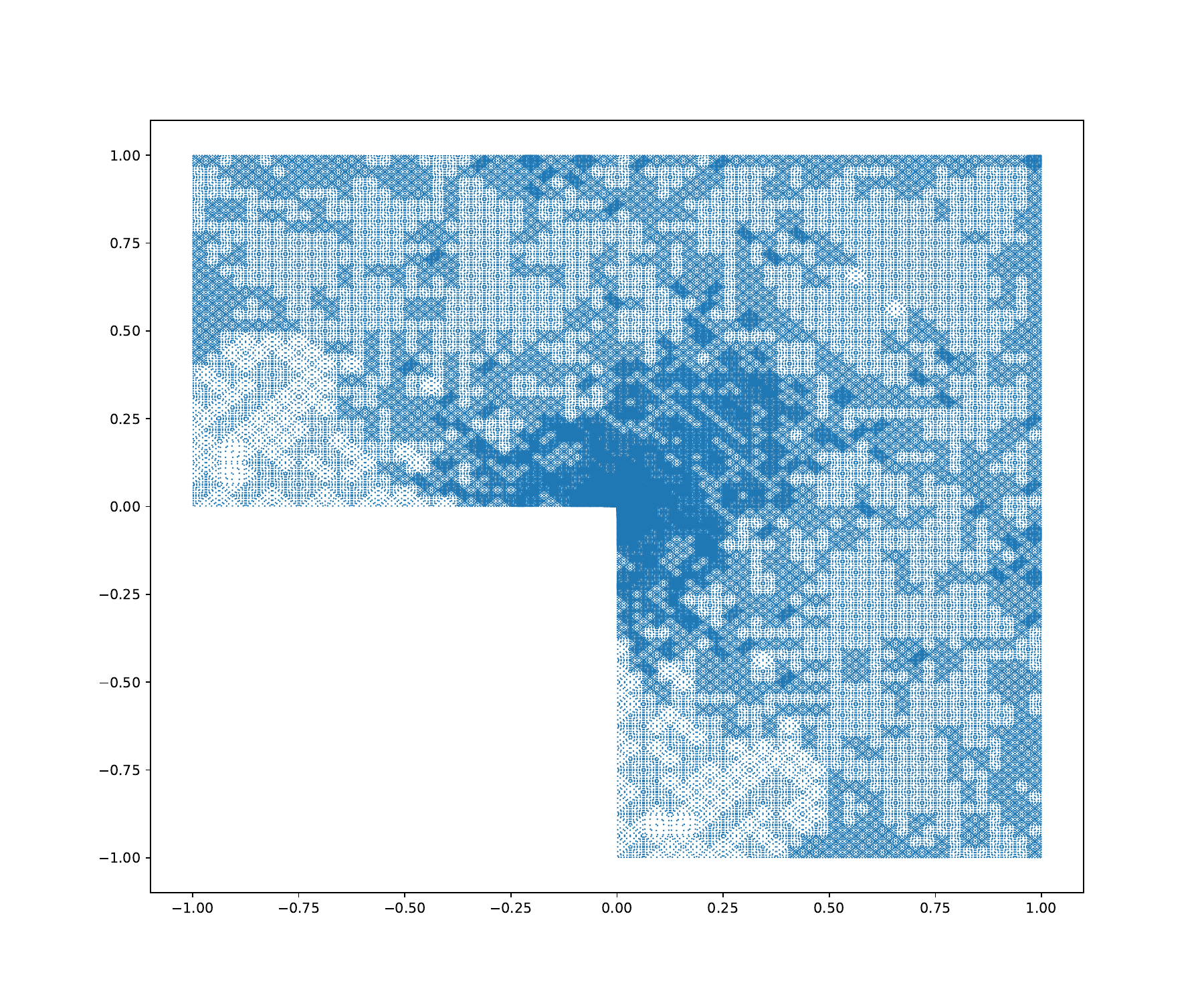}
    \caption{Set of quadrature points generated by the $h$-adaptive RVPINN for the L-shape domain model problem.}
    \label{fig:collocation}
\end{figure}

\emph{Remark 1.} We consider the following variational problem:  Find $u\in U$ such that
\begin{equation}
    b(u,v)=\left( \nabla u, \nabla v \right)_{\Omega} = \left(g ,v\right)_{\Gamma_N} =l(v), \; \forall v \in V,
\end{equation}
with $U$ being the trial space and $V$ being the test space. 
Let 
\begin{equation}
    \left( \cdot, \cdot  \right)_{V} = \left(\nabla \cdot ,  \nabla \cdot \right)_{\Omega},
\end{equation}
be the scalar product over the test space. Let $V_h = span \{e_1,..,e_N \} \subset V$ be the finite dimensional subset of the test space. Let $u_\theta$ be the neural network approximation of the solution $u$.
We introduce the Riesz representative of the residual $\phi^h \in V_h$ such that (its action on basis functions from $V_h$ is the same as the action of the residual (it always exists according to the Riesz representation theorem)
\begin{equation}
    \left( \phi^h , v_h  \right)_{V} = b \left( u_{\theta}, v_h \right) - l(v_h),
\end{equation}
and $v_h = \sum_i \eta_i e_i$ is an arbitrary element of $V_h$.
To compute the Riesz representative of the residual $\phi^h$ since
\begin{equation}
    \| \phi^h \|_V = \| Bu_{\theta}-l \|_{V'},
\end{equation}
and we want to minimize the dual norm; we have the following system of equations for all $v_h$

\begin{equation}
    \left( \phi^h , v_h  \right)_{V} = b \left( u_{\theta}, v_h \right) - l(v_h) = \left( \nabla u_\theta, \nabla v\right)_V - \underbrace{\left(\frac{\partial u_\theta}{\partial n},v_h\right)_{\Gamma_N}}_{\left(g,v_h\right)_{\Gamma_N}}.
\end{equation}

It can be rewritten in the following matrix form
\begin{equation}
    {\bf G} \phi^h = {\bf T^x} [\frac{\partial u_\theta}{\partial x}]+{\bf T^y} [\frac{\partial u_\theta}{\partial y}] - {\bf L}
\end{equation}

\begin{equation}
{\bf G}_{ij} = \left(e_i,e_j\right),
\label{D.1}
\end{equation}

\begin{equation}
{\bf T^x}_{ij} = \frac{\partial e_i}{\partial x} (q_j) w_j, 
\label{D.2}
\end{equation}
\begin{equation}
{\bf T^y}_{ij} = \frac{\partial e_i}{\partial y} (q_j) w_j,
\label{D.3}
\end{equation}
\begin{equation}
[\frac{\partial u_\theta}{\partial x}]_j = \frac{\partial u_\theta}{\partial x}(q_j),
\label{D.4}
\end{equation}
\begin{equation}
[\frac{\partial u_\theta}{\partial y}]_j = \frac{\partial u_\theta}{\partial y}(q_j),
\label{D.5}
\end{equation}

\begin{equation}
{\bf L}_i=l(e_i) = \left(g,e_i\right)_{\Gamma_N},
\label{D.6}
\end{equation}

and $e_i$ is the basis of $V_h$.

\emph{Remark 2.} The decomposition (\ref{D.1}-\ref{D.6}) allows for easy communication between the $h$-adaptive FEM and RVPINN code, as it does not require the transfer of the computational mesh between the two codes. We only transfer matrices ${\bf G}$, ${\bf T^x}$, ${\bf T^y}$, ${\bf L}$, and the list of quadrature points $\{ q_i \}_i$ where we evaluate the neural network approximation of the solution.

\section{$h$-adaptive robust variational physics informed neural networks}

\begin{enumerate}
\item \texttt{FeniCS} code generates 
$G \in \mathbb{R}^{M \times N}$ Gram matrix,
$T \in \mathbb{R}^{M \times Q \times 2}$ quadrature points matrix,
$L \in \mathbb{R}^{M \times 1}$ right-hand-side vector,
$X \in \mathbb{R}^{2}$ quadrature points coordinates,
$D$ list of Dirichlet degrees of freedom,
coordinates of quadrature points on a current (coarse) mesh — $X = (x_{i})_{i=1}^{Q}$, and fully refined (fine) mesh — $\tilde{X} = (\tilde{x}_{i})_{i=1}^{\tilde{Q}}$.
Here $G_{ij} = (e_{i}, e_{j})_{V}$,  $T_{i q \alpha} = \partial_{\alpha} e_{i}(x_{q}) w_{q}$, $w_{q}$ are the quadrature weight (including jacobian), and $L_{i} = l(e_{i})$.

\item {\texttt{FeniCS} code sends these matrices and vectors to \texttt{RVPINN} code}

\item \texttt{RVPINN} code constructs the loss function\\
\begin{equation}
\mathcal{L}(\theta) = R_{0}^{T} \hat{G}^{-1} R_{0}, 
\end{equation}
where
$R_{0} = \hat{T} : \nabla u_{\theta} - \hat{L}$, $\nabla u_{\theta} = (\nabla u_{\theta}(x_{i}))_{i=1}^{N}$,
and $\hat{G}$ are $G$ with removed rows and columns from $\mathcal{D}$;
$\hat{T}$ is $T$ with removed rows from $\mathcal{D}$; and
$\hat{L}$ is $L$ with removed entries at indices from $\mathcal{D}$.

\item \texttt{RVPINN} minimizes the loss using the ADAM algorithm \cite{ADAM}. \texttt{RVPINN} breaks the training if the robust loss is not decreasing (it stagnates due to the oscillatory term). \texttt{RVPINN} stops the $h$-adaptive RVPINN algorithm  if the robust loss is smaller than the required accuracy.

\item \texttt{RVPINN} code sends $\nabla u_{\theta} = (\nabla u_{\theta}(x_{i}))_{i=1}^{N}$ to \texttt{FeniCS} code computed  at quadrature points of the current (coarse) mesh as well as of the fully refined (fine) mesh. 

\item \texttt{FeniCS} solves 
\begin{equation}
G \phi = T^{x}\!\left[ \frac{\partial u_{\theta}}{\partial x} \right] 
+ T^{y}\!\left[ \frac{\partial u_{\theta}}{\partial y} \right] - L
\end{equation}
using automatic $h$-adaptivity

\item go to 1
\end{enumerate}

\section{Numerical results}

\begin{figure}
    \centering
    \includegraphics[width=0.33\linewidth]{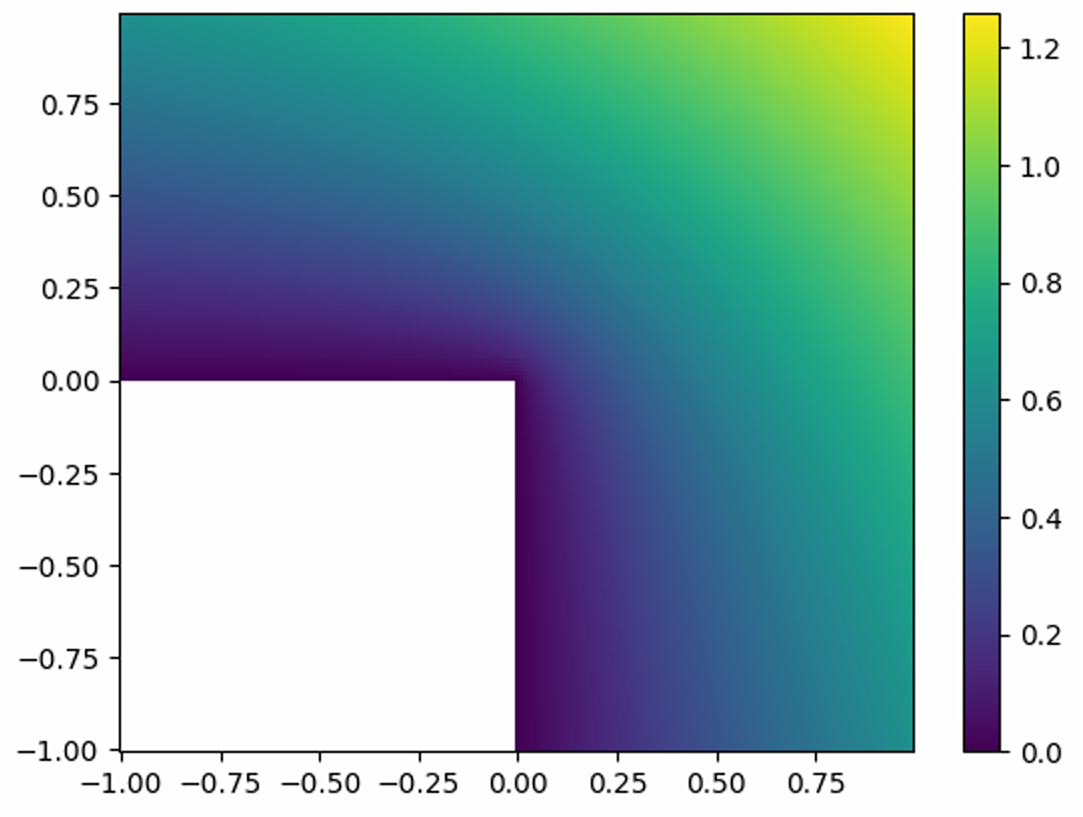}\includegraphics[width=0.33\linewidth]{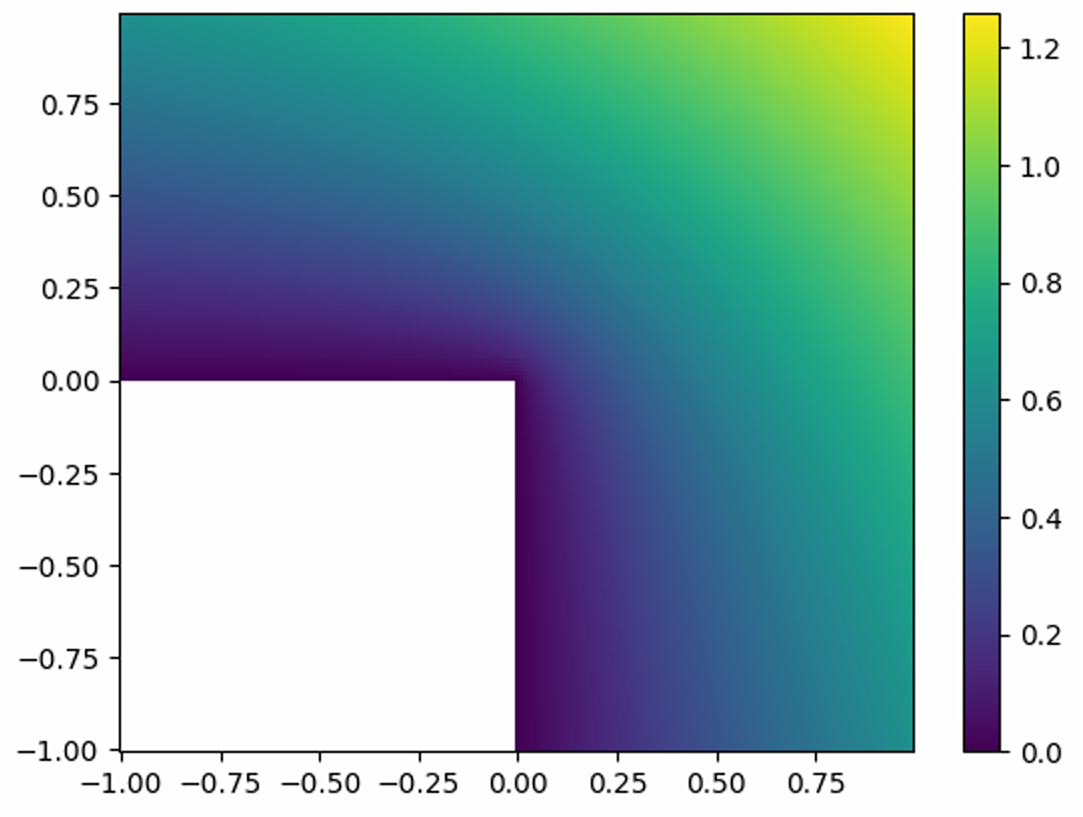}\includegraphics[width=0.33\linewidth]{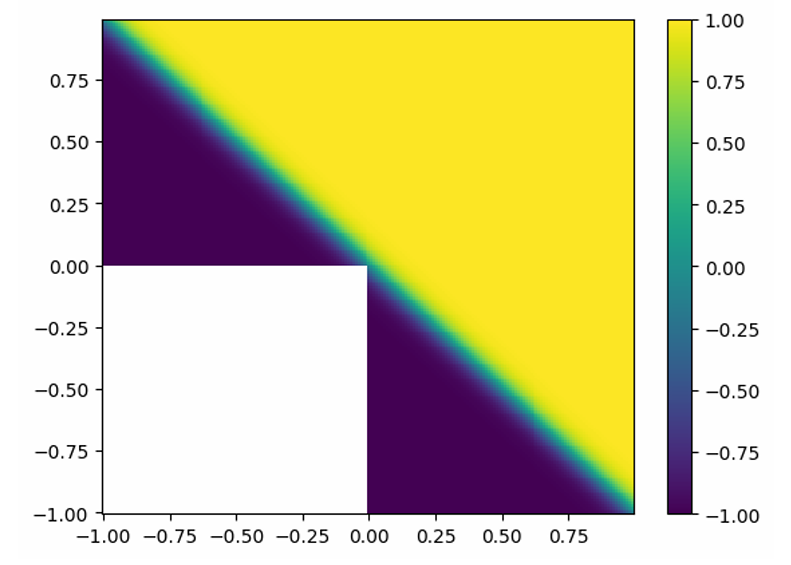}
    \caption{{\bf Left panel} Solution of the L-shape domain model problem. {\bf Middle panel} Solution of the Allen-Cahn problem $\Delta u -u^3+u=0$ with zero Dirichlet and $\nabla \cdot u =0 $ Neumann b.c. 
    {\bf Right panel} Solution of the Allen-Cahn problem $\epsilon \Delta u +u^3-u=0$ with $\epsilon=0.05$, and Dirichlet b.c. assuming the manufactured solution $u(x,y)=\tanh(\frac{d(x,y)}{\epsilon \sqrt{2}})$.}
    \label{fig:6c}
\end{figure}

In this section, we present the numerical results of the $h$-adaptive robust variational physics informed neural networks. We solve two numerical problems: the L-shape domain model problem and the non-linear Allen-Cahn equations with manufactured solutions; see Figure \ref{fig:6c}.

\subsection{L-shape domain model problem}

\begin{figure}
    \centering
    \includegraphics[width=0.45\linewidth]{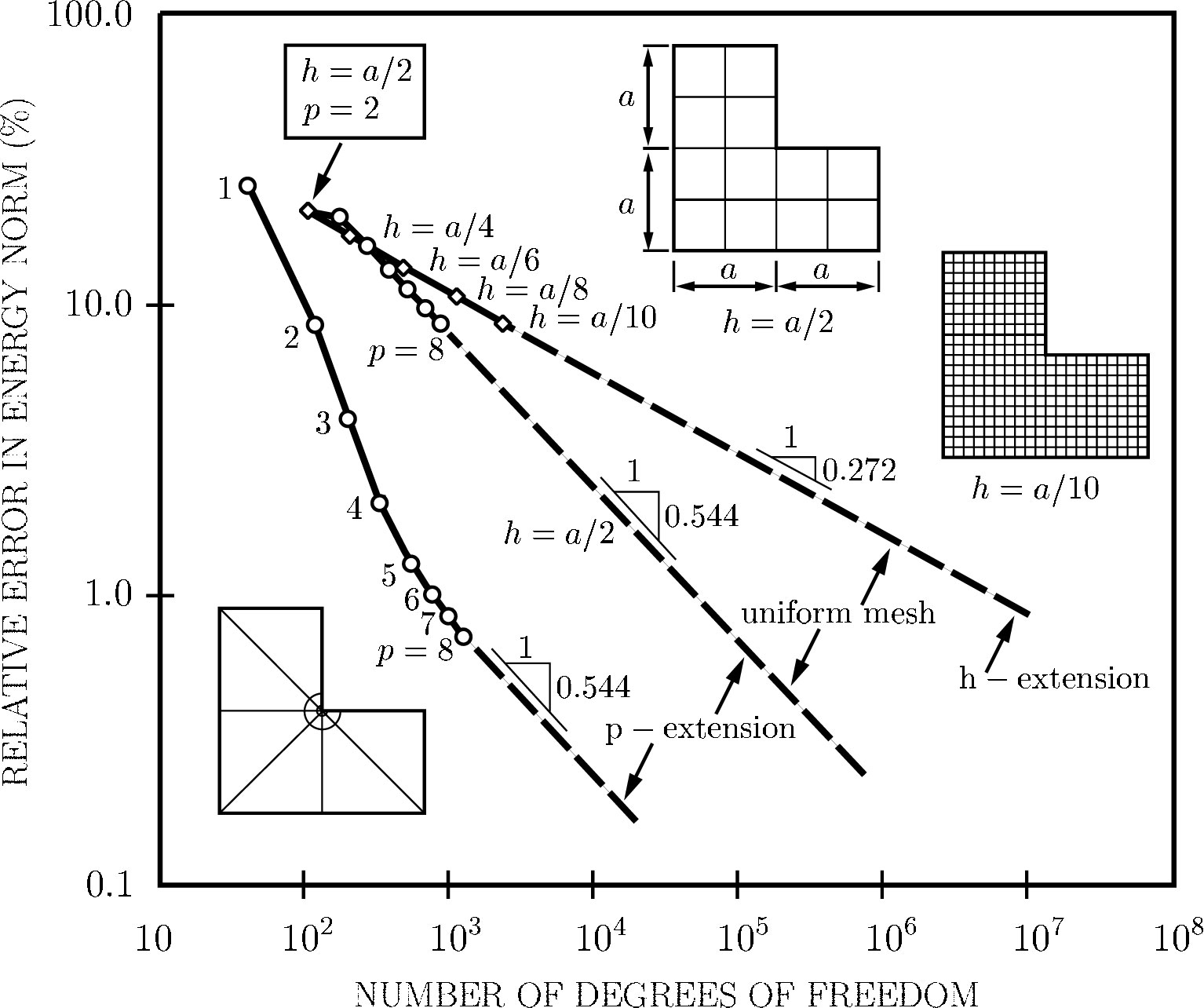}    \includegraphics[width=0.4\linewidth]{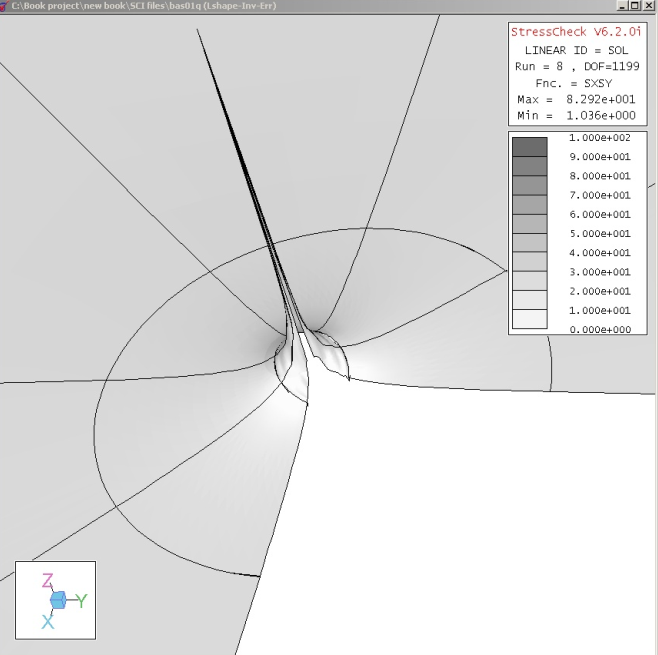}
    \caption{L-shape domain model problem for testing convergence of adaptive methods.}
    \label{fig:b}
\end{figure}

The L-shape domain problem is a model academic problem formulated by Babuška in 1986 (see Figure \ref{fig:6c} \cite{Ivo1,Ivo2,Ivo3} to test the convergence of the adaptive algorithms. The problem is illustrated in Figure \ref{fig:b}. The problem consists of solving the temperature distribution over the L-shaped domain $\Omega=[-1,1]^2 \setminus [-1,0)^2$, with fixed zero temperature in the internal part of the boundary $\Gamma_D = \{ (x,y):x\in [-1,0],y=0 \}\cup \{(x,y):x=0, y\in [-1,0]\}$ and the Neumann boundary condition prescribing the heat transfer on the external boundary $\Gamma_N=\partial \Omega \setminus \Gamma_D$.
There is a single singularity in the central point of the domain (the gradient of temperature goes to infinity at $(0,0)$), so the accurate numerical solution requires a sequence of adaptations in the direction of the central point.
The problem can be summarized as follows:
Find the temperature distribution
\begin{equation}
u : R^{2} \supset \Omega \ni x \rightarrow u(x) \in R
\label{b1}
\end{equation}

such that
\begin{equation}
\sum_{i=1}^{2} \frac{\partial^{2} u}{\partial x_{i}^{2}} = 0 
\quad \text{in } \Omega
\label{b2}
\end{equation}

with boundary conditions
\begin{equation}
u = 0 \quad \text{on } \Gamma_{D}
\label{b3}
\end{equation}

\begin{equation}
\frac{\partial u}{\partial n} = g \quad \text{on } \Gamma_{N}
\label{b4}
\end{equation}
with $n$ being the unit normal vector outward to $\partial \Omega$, and
 defined in the radial system of coordinates with
the origin point $O=(0,0)$, based on the gradient of the assumed known exact solution to the L-shape domain problem.

\begin{equation}
g(r, \theta) = r^{\frac{2}{3}} \sin\!\left( 
\frac{2}{3}\!\left( \theta + \frac{\Pi}{2} \right) 
\right)
\label{b5}
\end{equation}

\begin{figure}
    \centering
    \includegraphics[width=0.7\linewidth]{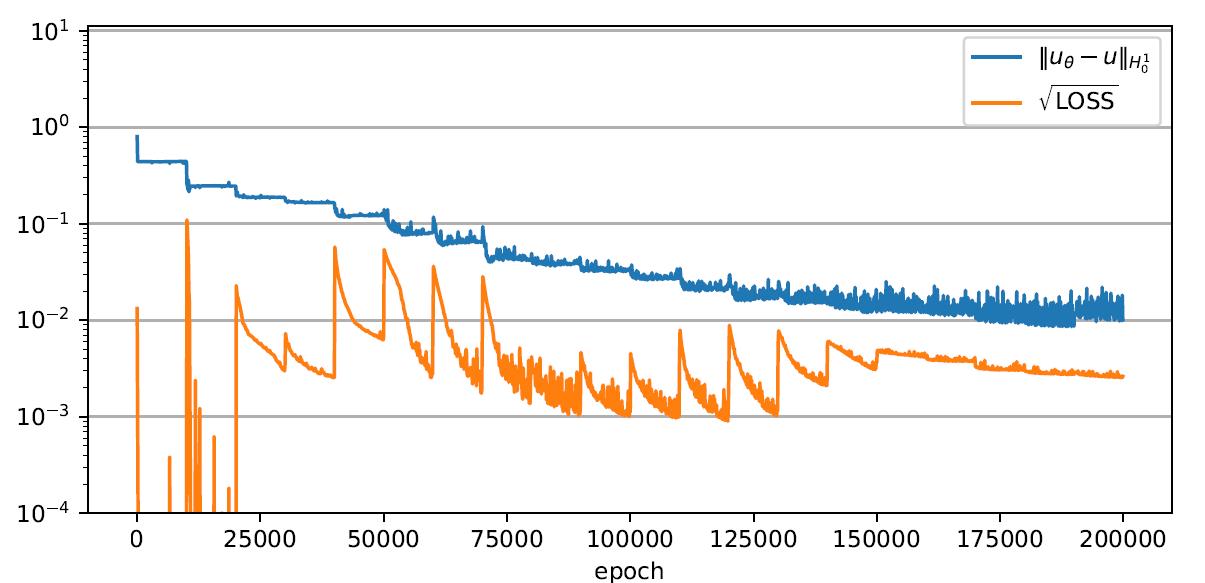}
    \caption{Convergence of the RVPINN with $h$-adaptive FEM computing optimal test functions for L-shape domain model problem. Every 10,000 iterations of the \texttt{RVPINN} code we run \texttt{FeniCS} code to refine the test space and provide more accurate robust loss for \texttt{RVPINN}.}
    \label{fig:4c}
\end{figure}

We execute the $h$-adaptive RVPINN algorithm for the L-shape domain model problem

\begin{enumerate}
\item \texttt{FeniCS} starts from an initial mesh consisting of three elements with quadratic shape functions.
\item \texttt{FeniCS}  generates $G_{ij} = (e_{i}, e_{j})_{H^1}=\int\limits_\Omega \nabla e_i \cdot \nabla e_j d\Omega$, the quadrature points matrix $T$ constructed by considering Gaussian quadratures over finite elements of the computational mesh, the quadrature points coordinates matrix $X$, the list of Dirichlet nodes located in the interior part of the L-shape boundary, as well as the right-hand side vector $L_{i} = l(e_{i}) = \int\limits_{\Gamma_N} g e_i dS$. The quadrature points generated by \texttt{FeniCS} after 20 iterations of $h$-refinements are presented in Figure \ref{fig:collocation}.
\item \texttt{FeniCS} code sends to the \texttt{RVPINN} code
    \begin{itemize}
    \item Gram matrix $G$
    \item Quadrature points matrix $T$
    \item Right-hand-side vector $L$
    \item List $\mathcal{D}$ of Dirichlet boundary DoFs
    \item Coordinates of quadrature points on a
        \begin{itemize}
        \item current (coarse) mesh — $X = (x_{i})_{i=1}^{Q}$
        \item fully refined (fine) mesh — $\tilde{X} = (\tilde{x}_{i})_{i=1}^{\tilde{Q}}$
        \end{itemize}
    \end{itemize}
\item \texttt{The RVPINN} code employs the NN presented in Figure \ref{fig:10} to approximate the solution. It constructs the loss function\\
\begin{equation}
\mathcal{L}(\theta) = R_{0}^{T} \hat{G}^{-1} R_{0}, 
\end{equation}
where
$R_{0} = \hat{T} : \nabla u_{\theta} - \hat{L}$, $\nabla u_{\theta} = (\nabla u_{\theta}(x_{i}))_{i=1}^{N}$,
and $\hat{G}$ is $G$ with removed rows and columns from $\mathcal{D}$,
$\hat{T}$ is $T$ with removed rows from $\mathcal{D}$, and
$\hat{L}$ is $L$ with removed entries at indices from $\mathcal{D}$.

\item \texttt{RVPINN} minimizes the loss using the ADAM algorithm \cite{ADAM}. The convergence of the training is presented in Figure \ref{fig:4c}.
\item \texttt{RVPINN} breaks the training after 10,000 iterations.
\item \texttt{RVPINN} code evaluates $\nabla u_{\theta}$ at points $X$ and $\tilde{X}$.
\item \texttt{RVPINN} code sends $\nabla u_{\theta} = (\nabla u_{\theta}(x_{i}))_{i=1}^{N}$ to \texttt{FeniCS} code computed  at quadrature points of current (coarse) mesh as well as of the fully refined (fine) mesh. 

\item \texttt{FeniCS} solves 
$G \phi = T^{x}\!\left[ \frac{\partial u_{\theta}}{\partial x} \right] 
+ T^{y}\!\left[ \frac{\partial u_{\theta}}{\partial y} \right] - L$
using automatic $h$-adaptivity

\item go to 2
\end{enumerate}

\begin{figure}
    \centering
    \includegraphics[width=0.7\linewidth]{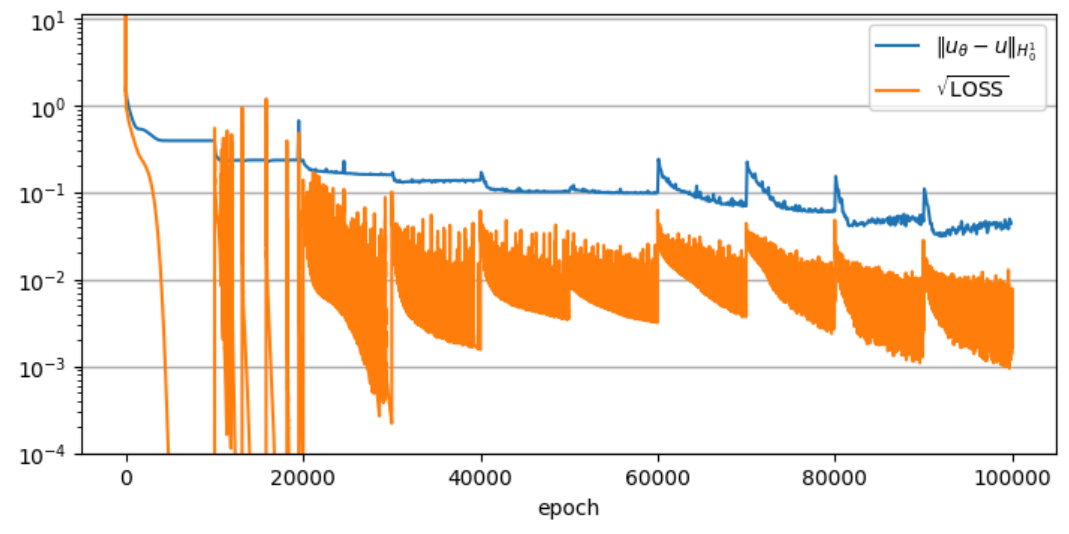}
    \caption{Convergence of the RVPINN with $h$-adaptive FEM computing optimal test functions for Allen-Cahn problem.}
    \label{fig:5c}
\end{figure}

We can solve the L-shaped domain problem using
the $h$-adaptive finite element method \texttt{FeniCS}, computing the Riesz representative of the residual and training the Robust Variational Physics Informed Neural Network \texttt{(RVPINN} ) for the neural network solution of the L-shaped domain model problem. The \texttt{FeniCS} code generates high quality test functions for RVPINN
The \texttt{RVPINN} code works with the resulting quadrature points. Now, the question arises: why is this method more interesting than just using \texttt{the FeniCS} code to solve the L-shaped domain problem?
We can replace the L-shape domain problem with a non-linear problem, e.g., the Allen-Cahn equation.

\subsection{Non-linear Allen-Cahn problem with manufactured solution from L-shape domain problem}

First, we consider the Allen-Cahn equation of the form
\begin{equation}
\Delta u-u^3+u=0.
\label{eq:AC1}
\end{equation}
on the L-shape domain $\Omega=[-1,1]^2 \setminus [-1,0)^2$.
We assume the same manufactured solution as for the L-shaped domain model problem.
Namely, we define the 
radial system of coordinates with
the origin point $O=(0,0)$,
and assume the manufactured solution takes the form
\begin{equation}
u(r, \theta) = r^{\frac{2}{3}} \sin\!\left( 
\frac{2}{3}\!\left( \theta + \frac{\Pi}{2} \right) 
\right)
\label{b55}
\end{equation}
with zero Dirichlet boundary conditions
$u = 0$ on $\Gamma_D = \{ (x,y):x\in [-1,0],y=0 \}\cup \{(x,y):x=0, y\in [-1,0]\}$ 
and Neumann boundary conditions
$\frac{\partial u}{\partial n} = g$ on $\Gamma_{N}=\partial \Omega \setminus \Gamma_D$, where $n$ is the unit normal vector outward to $\partial \Omega$, and $g$ is the  gradient of the assumed known exact solution \eqref{b55}.
We employ the same technique, namely \texttt{the FeniCS} code computing the Riesz representative of the residual, and \texttt{the RVPINN} code, now solving the non-linear Allen-Cahn problem with the same cost as the linear L-shaped domain model problem.
The resulting convergence is presented in Figure \ref{fig:5c}. We have obtained the solution to the non-linear problem with the same computational cost as for the linear problem.

\subsection{Non-linear Allen-Cahn equations with the hyperbolic tangent manufactured solution}

Second, we consider the Allen–Cahn equation of the form
\begin{equation}
-\varepsilon^2 \Delta u + (u^3-u) = f
\qquad \text{in } \Omega=[-1,1]^2 \setminus [-1,0)^2
\label{eq:allen_cahn}
\end{equation}
subject to Dirichlet boundary conditions.
As a manufactured solution, we choose
\begin{equation}
u(x,y)
=
\tanh\left(
\frac{x+y-1}{\sqrt{2}\varepsilon}
\right).
\label{eq:allen_cahn_exact}
\end{equation}
Introducing
\begin{equation}
z=\frac{x+y-1}{\sqrt{2}\varepsilon},
\end{equation}
we have
\begin{equation}
u(x,y)=\tanh(z).
\end{equation}
Since
\begin{equation}
\frac{\partial z}{\partial x}
=
\frac{\partial z}{\partial y}
=
\frac{1}{\sqrt{2}\varepsilon},
\end{equation}
the second derivatives are given by
\begin{equation}
u_{xx}
=
-\frac{1}{\varepsilon^2}
\tanh(z)\operatorname{sech}^2(z),
\qquad
u_{yy}
=
-\frac{1}{\varepsilon^2}
\tanh(z)\operatorname{sech}^2(z).
\end{equation}
Consequently,
\begin{equation}
\Delta u
=
-\frac{2}{\varepsilon^2}
\tanh(z)\operatorname{sech}^2(z).
\end{equation}
Using the identity
\begin{equation}
\operatorname{sech}^2(z)
=
1-\tanh^2(z),
\end{equation}
we obtain
\begin{equation}
-\varepsilon^2\Delta u
=
2\tanh(z)\left(1-\tanh^2(z)\right)
=
2(u-u^3).
\end{equation}
Substitution into~\eqref{eq:allen_cahn} therefore gives
\begin{equation}
f
=
2(u-u^3)+(u^3-u)
=
u-u^3.
\end{equation}
Hence, the corresponding manufactured forcing term is
\begin{equation}
f(x,y)
=
\tanh\left(
\frac{x+y-1}{\sqrt{2}\varepsilon}
\right)
-
\tanh^3\left(
\frac{x+y-1}{\sqrt{2}\varepsilon}
\right).
\label{eq:allen_cahn_forcing}
\end{equation}
The Dirichlet boundary conditions are prescribed directly from the
manufactured solution:
\begin{equation}
u|_{\partial\Omega}
=
\tanh\left(
\frac{x+y-1}{\sqrt{2}\varepsilon}
\right).
\label{eq:allen_cahn_bc}
\end{equation}

The Allen-Cahn equation represents a nonlinear reaction-diffusion system exhibiting bistability and sharp interface layers for small values of $\varepsilon$, making it a suitable benchmark for nonlinear solvers.

\begin{figure}
    \centering
    \includegraphics[width=0.7\linewidth]{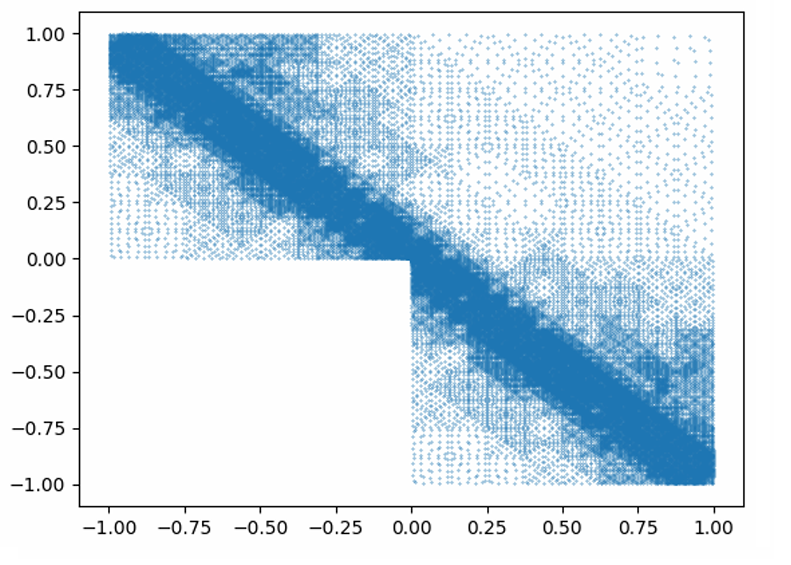}
    \caption{Distribution of the collocation points for the Allen-Cahn problem.}
    \label{fig:7c}
\end{figure}

\begin{figure}
    \centering
    \includegraphics[width=0.7\linewidth]{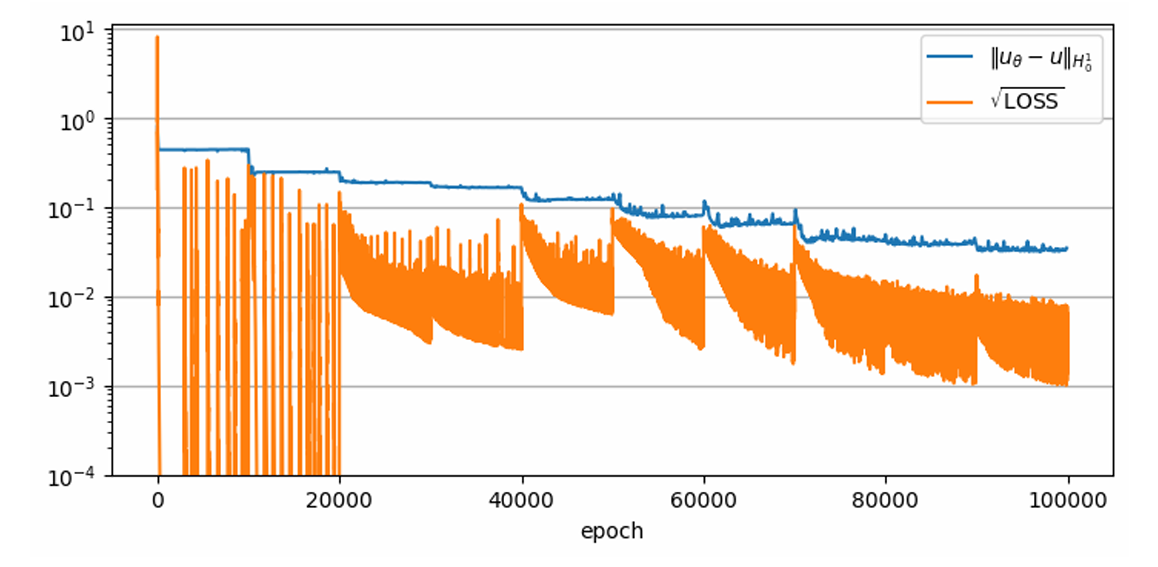}
    \caption{Convergence of the RVPINN with $h$-FEM computing optimal test functions for Allen-Cahn problem $\epsilon \Delta u +u^3-u=0$ with $\epsilon=0.05$, and Dirichlet b.c. assuming the manufactured solution $u(x,y)=\tanh(\frac{d(x,y)}{\epsilon \sqrt{2}})$.}
    \label{fig:8c}
\end{figure}

We apply the same algorithm of $h$-adaptive RVPINN for the solution of the Allen-Cahn equations. The final distribution of the collocation points is also presented in Figure \ref{fig:7c}. 
The convergence of the training for the Allen-Cahn problem with 
the manufactured solution of $u(x,y)=\tanh(\frac{d(x,y)}{\epsilon \sqrt{2}})$ is presented in Figure \ref{fig:8c}.
The computational cost of solving these non-linear problems is the same as the cost of solving the linear problems.

\section{Conclusions}
In this article, we have shown that $h$-adaptive finite element method can be combined with robust variational physics informed neural networks. The $h$-RVPINN method approximates the solution of a linear or nonlinear equation using a neural network. The test space used to construct a robust loss function is refined using the code of the $h$-adaptive finite element method. This code solves a symmetric positive definite problem related to the calculation of the Riesz representative of the residual. The resulting mesh and the test functions spanned on it are used to construct the Gram matrix utilized to create a robust loss function. Our method has been tested on the model problem of the L-shape domain and on the nonlinear Allen-Cahn equations. Future work may involve generalizing the method to three dimensions and testing it on the Fichera model problem.
The future work may involve an extension to \emph{hp2d} and \emph{hp3d} codes \cite{Demkowicz,Demkowicz2}.

\section{Acknowledgements}
This work has been supported by the National Science Centre, Poland grant no. 2025/57/B/ST6/00058.
The work is supported by the “Excellence initiative - research university” for AGH University of Krakow. The authors are grateful for the support from the funds that the Polish Ministry of Science and Higher Education assigned to AGH University of Krakow.

\end{document}